\documentclass[11pt, reqno]{amsart}

\usepackage{lineno,hyperref}
\usepackage{cases}
\usepackage[square, comma, sort&compress, numbers]{natbib}%
\usepackage{float}
\usepackage{pifont}
\usepackage{bbding}
\usepackage{amssymb}
\usepackage{mathrsfs}
\usepackage{subfigure}
\usepackage{caption}
\usepackage{geometry}
\usepackage{color}
\usepackage{amsmath, amsthm, amscd, amsfonts, amssymb, graphicx, color}
\usepackage{lineno}
\usepackage{graphicx}
\usepackage{subfigure}
\usepackage{epsfig}
\newtheorem{theorem}{Theorem}

\newtheorem{lemma}{Lemma}
\newtheorem{proposition}{Proposition}

\newtheorem{corollary}{Corollary}

\numberwithin{equation}{section}
\numberwithin{equation}{section}
\numberwithin{dfn}{section}
\numberwithin{lemma}{section}
\numberwithin{theorem}{section}
\numberwithin{thm}{section}
\numberwithin{proposition}{section}
\numberwithin{rem}{section}

\newcommand{\D}{\mbox{$\mathbb{D}$}}

\newcommand{\C}{\mathbb C}
\newcommand{\dd}{\,\mathrm d}
\newcommand{\ord}{\operatorname{ord}}

\title[Sharp minimum-modulus constants for entire functions]
{Sharp minimum-modulus constants for\\ entire functions}

\author{Zhi-Gang Wang}
\address{\noindent Zhi-Gang Wang  \vskip.05in
School of Mathematics and Statistics, and Hunan Provincial University Key Laboratory for Big Data Analysis and Application, Hunan First Normal University,
Changsha 410205, Hunan, P. R. China.}
\email{sjyzhigangwang$@$hnfnu.edu.cn}

\date{\today}

\begin{document}

\begin{abstract}
We solve Problem~2.33 of Hayman and Lingham [Research Problems in Function Theory, 2019].
The infinite-order constant is $C(\infty)=-2$, and the finite-lower-order
constant satisfies $C(\lambda)=-2\log\lambda+O(\log\log\lambda)$ as
$\lambda\to\infty$. The lower estimates follow from a Green function
argument in disks tangent to the origin in power coordinates. P\'olya
peaks supply the growth majorants at finite lower order. At infinite
lower order, we obtain majorants with varying powers by applying an
infimum convolution to the inverse of the logarithmic growth function.
For sharpness, we concentrate the Riesz mass at prescribed zeros and use a
weighted $\bar\partial$ estimate to impose both the zero multiplicities
and the asymptotics of the maximum modulus. The lower estimate also
controls the proportion of good radii in short intervals.
\end{abstract}

\maketitle

\section{Introduction and statements of the main results}
\label{sec:intro}

The small values of an entire function on circles are governed by both
the growth of its maximum modulus and the distribution of its zeros.
Hayman \citep{Hayman52} established the logarithmic scale of the
minimum-modulus inequality at large lower order and identified the
triple logarithm in the infinite-order case. Hayman subsequently asked
for the leading constant at large lower order and the exact constant
at infinite order in the Canterbury problem list \citep{Hayman74}.
The question is reproduced as Problem~2.33 in
\citep[pp.~38--39]{HaymanLingham}.
Both answers have coefficient~$-2$.

For a nonconstant entire function $f$, write
\begin{equation}
  B_f(r)=\log\max_{|z|=r}|f(z)|,\quad
  b_f(r)=\log\min_{|z|=r}|f(z)|.
  \label{eq:moduli}
\end{equation}
Use the value $-\infty$ at a radius carrying a zero. The lower order
$\lambda(f)$ and order $\rho(f)$ are the lower and upper limits,
respectively, of $\log B_f(r)/\log r$. All expressions involving
iterated logarithms below are used for sufficiently large arguments.
For finite $\lambda$, let
\begin{equation}
 C(\lambda)=\inf_{\lambda(f)=\lambda}
           \limsup_{r\to\infty}\frac{b_f(r)}{B_f(r)},\quad
 C(\infty)=\inf_{\rho(f)=\infty}
           \limsup_{r\to\infty}\frac{b_f(r)}{B_f(r)\log\log B_f(r)}.
 \label{eq:constants}
\end{equation}
The extra factor $\log\log B_f$ in the second expression is
$\log\log\log M(r,f)$. The bounds recorded in
\citep[Problem~2.33]{HaymanLingham} are
\begin{equation}
 -2.19\log\lambda<C(\lambda)<-0.09\log\lambda,
 \quad -2.19<C(\infty)<-0.09,
 \label{eq:hayman}
\end{equation}
with the first pair of inequalities valid for all sufficiently large
$\lambda$.

At small order the $\cos\pi\lambda$ estimates and their refinements
give a different growth regime. Barry \citep{Barry62} established
density estimates for circles with lower bounds on the modulus.
The results of Heins \citep{Heins48} and Kjellberg \citep{Kjellberg63}
relate exceptional behaviour of the minimum modulus at small lower
order to restrictions on the maximum modulus. At order one, Hayman
\citep{Hayman75} studied the relation between growth type and the
minimum modulus, and Drasin \citep{Drasin96} developed related
constructions using Fryntov's method. More recently, Rippon and
Stallard \citep{RipponStallard21} used subharmonic approximation to
construct functions with specified behaviour of the minimum modulus
on sets of radii. Nicks, Rippon and Stallard \citep{NicksRipponStallard21}
used that method to study iteration of the minimum modulus at order
one half and minimal type.

Hayman's survey \citep{Hayman78} places the estimates for circles
alongside estimates on sets tending to infinity. The geometry of the
set matters here. A set that meets every circle can be the union of
many disconnected pieces. The connected-set problem of Hayman and
Kjellberg \citep{HaymanKjellberg83} treats a different restriction on
those small values. Bishop \citep[Corollary~13.1]{Bishop15} obtained the
infinite-order scale in the class of entire functions with three finite
singular values. His construction puts high-multiplicity zeros along a
spiral so that every sufficiently large circle passes near one of them.
We also arrange zeros at densely spaced radii, with multiplicities
controlled by a prescribed majorant for $B_f$.

For the lower estimate, the starting point is a short annulus on which
$B_f$ has a power majorant. A Green function estimate gives a bound on
the Riesz mass near each arc of the annulus. The coefficient $2$ comes
from the harmonic majorant $2\Re(w)$ of $|w|^2$ on $|w-1|<1$.
An inward circle with a coarser lower bound controls the harmonic
remainder. The local mass bound then gives a lower bound valid on most
circles in a short radial interval. The same disk in power coordinates
supplies the mass that can be placed at a zero. Its compact subharmonic
model has mass supremum $2$, as shown in Section~\ref{sec:model}.

\begin{theorem}\label{thm:finite}
There are absolute constants $C_1,C_2>0$ such that, for all
sufficiently large $\lambda$,
\begin{equation}
 -2\log\lambda-C_1\log\log\lambda\leq C(\lambda)
 \leq-2\log\lambda+C_2(1+\log\log\log\lambda).
 \label{eq:finite-two-sided}
\end{equation}
In particular,
$\lim_{\lambda\to\infty} C(\lambda)/\log\lambda=-2$.
For each sufficiently large $\lambda$, there is an entire function
$f_\lambda$ with
$f_\lambda(0)=1$, $\lambda(f_\lambda)=\rho(f_\lambda)=\lambda$, and
\begin{equation}
  B_{f_\lambda}(r)=r^\lambda\bigl(1+O_\lambda(r^{-2})\bigr).
  \label{eq:finite-type}
\end{equation}
Moreover,
\begin{equation}
  \limsup_{r\to\infty}\frac{b_{f_\lambda}(r)}{B_{f_\lambda}(r)}
  \leq -2\log\lambda+O(1+\log\log\log\lambda),
  \label{eq:finite-main}
\end{equation}
where the implied constant is absolute.
\end{theorem}

At infinite lower order there need not be P\'olya peaks of any finite
order. We select radii with varying powers and control the logarithm of
the power by the triple logarithm of the maximum modulus.

\begin{theorem}\label{thm:infinite}
One has $C(\infty)=-2$. There is an entire function $f$ of infinite
lower order with $f(0)=1$ that attains this constant. For all sufficiently
large $r$, it satisfies
\begin{equation}
  B_f(r)=e^r\bigl(1+O(r^{-1})\bigr),\quad
  b_f(r)\leq -2e^r\log r+O\bigl(e^r(1+\log\log\log r)\bigr).
  \label{eq:infinite-growth-main}
\end{equation}
\end{theorem}

At infinite lower order, the proof also gives a quantitative approach
to the optimal lower bound along arbitrarily large radii. For the
extremal function in Theorem~\ref{thm:infinite}, the normalized minimum
modulus approaches $-2$ in measure on intervals $[a,a+1]$ as
$a\to\infty$. These conclusions are recorded in
Section~\ref{sec:consequences}.

This paper is organized as follows. Section~\ref{sec:local-lower}
proves the lower estimate on a short annulus. Section~\ref{sec:peaks}
selects the radii for applying this estimate and proves the lower
bounds in Theorems~\ref{thm:finite} and~\ref{thm:infinite}.
Sections~\ref{sec:prelim} and~\ref{sec:model} give the weighted
interpolation and the local mass calculation. Sections~\ref{sec:finite}
and~\ref{sec:infinite} complete the proofs of the main theorems, and
Section~\ref{sec:consequences} gives consequences for the set of radii.

\section{A lower estimate near a power majorant}
\label{sec:local-lower}

Write $u=\log|f|$, $B=B_f$, and $b=b_f$. Throughout this section, we
assume $f(0)=1$. Let \[D(z,s)=\{w\in\C:|w-z|<s\}\] and $G_D$
be the positive Green function on a disk $D$, with singularity
$-\log|z-w|$ at its pole $w$. All constants in this section are absolute.
Lower bounds on some circle in an interval in terms of the norm on
a larger circle have been studied by Popov \citep{Popov22}. We first
use an estimate of that kind on a circle well inside the annulus of
interest. Its constant can be coarse, because the second estimate
uses it only through the inward Green function comparison.

\begin{lemma}\label{lem:seed}
Let $p\geq 4$ and $d>0$. There exists
$r\in[d,de^{1/(2p)}]$ such that
\begin{equation}
 b(r)\geq -C p\log p\,B(de^{2/p}).
 \label{eq:seed}
\end{equation}
\end{lemma}

\begin{proof}
Put $R_2=de^{2/p}$ and choose $R_1\in[de^{1/p},de^{3/(2p)}]$
so that there is no zero on $|z|=R_1$. Jensen's formula gives
$n(R_1)\leq2p B(R_2)$, where $n$ counts zeros with multiplicity. In
$D(0,R_1)$, the function \[H=u+\sum_{|a|<R_1}G_{D(0,R_1)}(\,
\cdot\,,a)\] is harmonic, $H\leq B(R_1)$, and $H(0)\geq0$.
By Harnack's inequality applied to $B(R_1)-H$, one has
$H(z)\geq-Cp B(R_2)$ for $|z|\leq de^{1/(2p)}$.

Each Green term on $|z|=r$ is bounded by
$\log(2R_1/|r-|a||)$. If $I=[d,de^{1/(2p)}]$, the average of this
last function on $I$ is at most $1+\log(4R_1/|I|)$, by centering an
interval of the same length at $|a|$. This is at most $C\log p$.
Sum over the zeros and choose a radius in $I$ where the sum is no
larger than its average. The Poisson--Jensen representation gives
\eqref{eq:seed}.
\end{proof}

\begin{lemma}\label{lem:local-lower}
Let $p$ be sufficiently large, let $a,A>0$, and suppose that
\begin{equation}
 B(t)\leq A(t/a)^p\quad
 \text{whenever } |p\log(t/a)|\leq12\log p.
 \label{eq:power-majorant}
\end{equation}
Put $I_{a,p}=[a,a(1+1/(8\log p))^{2/p}]$. Outside a subset of
$I_{a,p}$ of relative Lebesgue measure at most $C(\log p)^{-2}$,
\begin{equation}
   b(r)\geq -A\bigl(2\log p+C\log\log p\bigr).
   \label{eq:local-bound}
\end{equation}
\end{lemma}

\begin{proof}
Set $\delta=1/\log p$, $s_0=p^{-3}$, and use Lemma~\ref{lem:seed}
at $d=as_0^{2/p}$. The resulting radius is $as^{2/p}$ with
$s_0\leq s\leq e^{1/4}s_0$. Since $p\log(de^{2/p}/a)=-6\log p+2$,
\eqref{eq:power-majorant} gives $B(de^{2/p})\leq e^2 A s_0^2$.
Thus
\begin{equation}
   b(as^{2/p})\geq -C A p\log p\,s_0^2.
   \label{eq:local-seed}
\end{equation}

Take $J=\lceil20\pi p/\delta\rceil$ equally spaced directions of
arguments $\theta_j$, and write $a_j=ae^{i\theta_j}$. For
$R\in[1-2p^{-5},1-p^{-5}]$, let $D=D(1,R)$. On the right half-plane,
use the principal branch of $w^{2/p}$. The functions
$f(a_j w^{2/p})$ are holomorphic in a neighborhood of $\overline D$.
Choose $R$ so that none has a zero on $\partial D$. The images of
$\overline D$ lie in the range of \eqref{eq:power-majorant} because
\[p\log(|a_jw^{2/p}|/a)=2\log|w|\] and \[p^{-5}\leq |w|\leq2.\]
In particular, the majorant is $A|w|^2$ in these coordinates.
The point $s$ belongs to every such $D$, since $1-R\leq2p^{-5}<s$.
Define on $D$,
\begin{equation}
 V_j(w)=A(2\Re(w)+R^2-1)-u(a_j w^{2/p}).
 \label{eq:potential}
\end{equation}
On $\partial D$, the harmonic term equals $A|w|^2$. In $D$ it is
at least $A|w|^2$. Thus $V_j$ is nonnegative and superharmonic, and
has the decomposition
\begin{equation}
 V_j(w)=h_j(w)+\sum_{\zeta\in Z_j}G_D(w,\zeta),\quad h_j\geq0,
 \label{eq:potential-decomp}
\end{equation}
where $Z_j$ is the multiset of zeros of $f(a_j w^{2/p})$ in $D$.
Subtracting their Green functions cancels the logarithmic
singularities, so $h_j$ is harmonic throughout $D$. Its boundary
values agree with those of $V_j$ and are nonnegative. The inward
circle chosen in \eqref{eq:local-seed} is free of zeros. In particular,
$V_j(s)$ is finite and
\begin{equation}
 \frac{V_j(s)}s\leq (2+O(p^{-2}\log p))A.
 \label{eq:inward-cost}
\end{equation}

To estimate the zero contribution, use the Green function identity
\begin{equation}
 e^{2G_D(w,\zeta)}=1+
 \frac{(R^2-|w-1|^2)(R^2-|\zeta-1|^2)}{R^2|w-\zeta|^2}.
 \label{eq:green-identity}
\end{equation}
Write $\Delta_D(v)=R^2-|v-1|^2$. We have
\[
 \Delta_D(s)=(s-(1-R))(R+1-s)=2s(1+O(p^{-2})).
\]
For $|\zeta-1|\leq\delta$, we also have
$\Delta_D(\zeta)/R^2=1+O(\delta^2)$ and
$|s-\zeta|^2=1+O(\delta)$. Therefore, the fraction in
\eqref{eq:green-identity} at $w=s$ is $2s(1+O(\delta))$.
Taking half the logarithm gives $G_D(s,\zeta)\geq s(1-C\delta)$,
uniformly in $j$ and $R$.
Consequently, the number $n_j$ of zeros in $|\zeta-1|\leq\delta$,
with multiplicities, satisfies
\begin{equation}
   n_j\leq (2+C\delta)A.
   \label{eq:local-mass}
\end{equation}
For general $\zeta\in D$, the bound $|s-\zeta|\leq3$ gives
\[
 G_D(s,\zeta)\geq \tfrac12\log(1+c s\Delta_D(\zeta))
 \geq c' s\Delta_D(\zeta).
\]
When $|w-1|\leq\delta/2$ and $|\zeta-1|>\delta$, we have
\[
 G_D(w,\zeta)\leq C(1+\log(1/\delta))(R^2-|\zeta-1|^2).
\]
Indeed, for $|\zeta-1|\leq1/2$, the last factor is bounded below and
$|w-\zeta|\geq\delta/2$. For $|\zeta-1|>1/2$, the distance
$|w-\zeta|$ is bounded below by an absolute constant. These estimates
follow directly from \eqref{eq:green-identity}. The two Harnack
comparisons, from $w$ to $1$ and from $1$ to $s$, give
\[
 h_j(w)\leq
 \frac{R+\delta/2}{R-\delta/2}
 \frac{R+1-s}{R-1+s}\,h_j(s)\leq C h_j(s)/s
 \quad (|w-1|\leq\delta/2).
\]
By
\eqref{eq:potential-decomp} and \eqref{eq:inward-cost}, we obtain
\begin{equation}
 V_j(w)\leq CA(1+\log(1/\delta))+
          \sum_{|\zeta-1|\leq\delta}\log\frac{2}{\bigl||w|-|\zeta|\bigr|},
 \quad |w-1|\leq\delta/2.
 \label{eq:radial-potentials}
\end{equation}
The last inequality uses the elementary upper bound
\[G_D(w,\zeta)\leq \log(2/|w-\zeta|)\] for the near zeros.

Let $I=[1,1+\delta/8]$ and $\tau=1-1/\log p$. If $n_j>0$, denote
by $S_j(x)$ the last sum in \eqref{eq:radial-potentials} divided by
$n_j$, with $|w|=x$. Jensen's inequality for the exponential gives
\[
  \int_I e^{\tau S_j(x)}\dd x
  \leq \frac{1}{n_j}\sum_{|\zeta-1|\leq\delta}
     \int_I \left(\frac{2}{|x-|\zeta||}\right)^\tau\dd x
  \leq \frac{C}{1-\tau}.
\]
The bound is uniform in the moduli of the zeros. For
$T=\log p+5\log\log p$, the union of the sets $S_j>T$ over the
indices with $n_j>0$ has length at most
\[CJ\log p\,e^{-\tau T}=O((\log p)^{-3}).\] Here
$J=O(p\log p)$ and \[e^{-\tau T}=O(p^{-1}(\log p)^{-5}).\]
The same exceptional set works simultaneously for the whole circle.
For every $x$ in the complement put
$r=ax^{2/p}$. For any point $z$ with $|z|=r$, choose a nearest
direction $\theta_j$. Then $z=a_jw^{2/p}$ for
\[w=x\exp(ip(\arg z-\theta_j)/2),\] taking the angular difference
of smallest absolute value. Our choices give $|w-1|\leq\delta/2$.
The harmonic term in \eqref{eq:potential} is positive there.
Using \eqref{eq:local-mass} and \eqref{eq:radial-potentials}, we have
\[
 u(z)\geq -V_j(w)
 \geq -CA(1+\log(1/\delta))-(2+C\delta)AT.
\]
This proves \eqref{eq:local-bound} on each of these circles.
The derivative of $x\mapsto ax^{2/p}$ is comparable to $a/p$
uniformly for $x\in I$, with absolute comparison constants. Since
$|I|=1/(8\log p)$, the excluded relative length is
$O((\log p)^{-2})$ also in the $r$ variable.
\end{proof}

\subsection{A criterion in terms of local zero counts}

The original problem links the constant with the number of zeros
in a small disk centered on the circle. The proof above gives a
bound for such counts and shows how a smaller count improves the
lower estimate. Write $n_f(E)$ for the number of zeros of $f$ in
$E$, counted with multiplicity, and put $\delta=1/\log p$.

\begin{proposition}\label{prop:zero-count}
Assume \eqref{eq:power-majorant}, with $p$ sufficiently large, and
retain the normalization $f(0)=1$. For every $|z_0|=a$ one has
\begin{equation}
 n_f\left(D\left(z_0,\frac{\delta a}{4p}\right)\right)
 \leq (2+C\delta)A .
 \label{eq:zero-count-small}
\end{equation}
Set
\[
 N_f(a,p)=\sup_{|z_0|=a}
 n_f\left(D\left(z_0,\frac{8\delta a}{p}\right)\right).
\]
Outside a subset of $I_{a,p}$ of relative length at most
$C(\log p)^{-2}$, one has
\begin{align}
 b_f(r)\geq{}-CA(1+\log\log p) 
 -\min\{N_f(a,p),(2+C\delta)A\}
              (\log p+5\log\log p).
 \label{eq:zero-count-transfer}
\end{align}
In particular, if $b_f(r)\leq -q A\log p$ on a subset of $I_{a,p}$
of larger relative length, where $0<q\leq 2$, then
\begin{equation}
 N_f(a,p)\geq
 A\left(q-O\left(\frac{1+\log\log p}{\log p}\right)\right).
 \label{eq:zero-count-necessity}
\end{equation}
\end{proposition}

\begin{proof}
In the proof of Lemma~\ref{lem:local-lower}, the inward radius
$as^{2/p}$ does not depend on the angle. Use the chart
$z=z_0w^{2/p}$ for any $|z_0|=a$. If
$|z-z_0|<\delta a/(4p)$, then
\[
 \left|p\operatorname{Log}(z/z_0)\right|
 \leq\frac{\delta}{2}.
\]
Consequently, the inverse coordinate
\[w=\exp((p/2)\operatorname{Log}(z/z_0))\] obeys
$|w-1|\leq\delta$. The disk count therefore follows from
\eqref{eq:local-mass}, which was derived solely from the
inward comparison and the growth majorant.

Conversely, if $|w-1|\leq\delta$, then
$|(1/p)\operatorname{Log}w|\leq2\delta/p$ and
$|z_0 w^{2/p}-z_0|<8\delta a/p$ for large $p$.
Thus every near zero in \eqref{eq:radial-potentials} lies in the
larger disk used to define $N_f(a,p)$. On the same good radii,
each sum in that inequality is at most the number of its
terms times $\log p+5\log\log p$. Bound that number using
both $N_f(a,p)$ and \eqref{eq:local-mass}. This proves
\eqref{eq:zero-count-transfer}.

The larger relative length in the last assertion guarantees a
radius, where both estimates for $b_f$ hold. At that radius, we have
\[
 N_f(a,p)\geq
 \frac{q A\log p-CA(1+\log\log p)}{\log p+5\log\log p}.
\]
Since $q\leq2$, this yields \eqref{eq:zero-count-necessity}.
\end{proof}

\section{Selection of the radii}
\label{sec:peaks}

For the lower estimates, every function under consideration is
transcendental. Write $f(z)=c z^m g(z)$, with $g(0)=1$ and $c\ne0$.
Then $B_f(r)=B_g(r)+\beta(r)$ and $b_f(r)=b_g(r)+\beta(r)$, where
$\beta(r)=m\log r+\log|c|$. By Cauchy's coefficient estimate,
$B_g(r)/\log r\to\infty$. It follows that $B_f(r)/B_g(r)\to1$ and
that the order and lower order of $f$ and $g$ agree. For each of
the two limsups in \eqref{eq:constants}, passing from $g$ to $f$
multiplies the quotient by a positive factor tending to $1$ and
adds a term tending to $0$. The limsup is therefore unchanged,
including when it has value $-\infty$. We may assume $f(0)=1$.

\subsection{Power majorants at finite lower order}

P\'olya peaks give power majorants for growth functions
\citep{DrasinShea72}. Their relation to the minimum modulus was
studied by Eremenko, Sodin and Shea \citep{EremenkoSodinShea90}.
We give the elementary peak argument in the form we use.

\begin{lemma}\label{lem:finite-peaks}
Let $B$ be positive and nondecreasing for all sufficiently large $r$
and suppose $\liminf_{r\to\infty}\log B(r)/\log r=\lambda<\infty$,
with $\lambda\geq0$. Given $L>0$ and $\varepsilon>0$, there are
arbitrarily large $a$ such that
\begin{equation}
 B(t)\leq e^\varepsilon B(a)(t/a)^\lambda
 \quad (|\log(t/a)|\leq L).
 \label{eq:polya-finite}
\end{equation}
\end{lemma}

\begin{proof}
Set \(g(x)=\log B(e^x)-\lambda x,\) so that
\[\liminf_{x\to\infty}\frac{g(x)}{x}=0.\] By monotonicity of $B$,
\begin{equation}
 g(y)\geq g(x)-\lambda(y-x)\quad (y\geq x)
 \label{eq:polya-one-side}
\end{equation}
on a sufficiently far half-line. Suppose that beyond some $X$, each
$x$ admits a $y$ with $|x-y|\leq L$ and $g(y)>g(x)+\varepsilon$.
Starting at any $x_0=x\geq X$, repeat this choice until an iterate
falls below $X$.

An infinite sequence of iterates tends to infinity, since $g$ is
bounded above on compact intervals and its values on the iterates
grow by at least $\varepsilon$ per step. For $t>x$ let $x_j$ be the
first iterate greater than $t$. Then $t-L\leq x_{j-1}\leq t$ and
$j\geq(t-x)/L$. From \eqref{eq:polya-one-side} it follows that
\[
 g(t)\geq g(x)+\varepsilon\bigl((t-x)/L-1\bigr)-\lambda L .
\]
This contradicts the lower limit of $g(t)/t$. Thus every such
sequence terminates. Its last iterate lies in $[X-L,X)$, and the
number of steps is at least $(x-X)/L$. If $K$ bounds $g$ above on
$[X-L,X]$, this yields $g(x)\leq K-\varepsilon(x-X)/L$ for every
$x\geq X$, again a contradiction. Arbitrarily large points $x$
therefore satisfy $g(y)\leq g(x)+\varepsilon$ for $|y-x|\leq L$.
Exponentiation gives \eqref{eq:polya-finite} with $a=e^x$.
\end{proof}

\subsection{Lower bound in Theorem~\ref{thm:finite}}
By Lemma~\ref{lem:finite-peaks}, for each fixed $p=\lambda$
sufficiently large, there are $a_k\to\infty$ and $\epsilon_k\to0$
such that
\[
 B(t)\leq (1+\epsilon_k)B(a_k)(t/a_k)^p
 \quad (|p\log(t/a_k)|\leq12\log p).
\]
Lemma~\ref{lem:local-lower} gives $r_k\geq a_k$, so that
$B(r_k)\geq B(a_k)$ and
\[
 \frac{b(r_k)}{B(r_k)}\geq
 -(1+\epsilon_k)(2\log p+C\log\log p).
\]
Let $k\to\infty$ and take the infimum over $f$ to obtain the lower
bound in \eqref{eq:finite-two-sided}.

\subsection{A majorant at infinite lower order}

This section constructs a suitable majorant to capture the local growth behaviour of \(F\).

\begin{lemma}\label{lem:infinite-peaks}
Let $F$ be continuous, strictly increasing and unbounded on a
half-line, with $F(x)/x\to\infty$. There exist sequences
$x_j\to\infty$, $p_j\to\infty$ and $\epsilon_j\downarrow0$ such that
\begin{equation}
 F(x_j+\sigma/p_j)\leq F(x_j)+\sigma+\epsilon_j,
 \quad |\sigma|\leq12\log p_j,
 \label{eq:inverse-majorant}
\end{equation}
Moreover, writing $v_j=F(x_j)$, the parameters obey
\begin{equation}
 p_j\leq C v_j(\log v_j)^2,\quad
 \epsilon_j\leq C\frac{(\log v_j)^4}{v_j}.
 \label{eq:inverse-majorant-rates}
\end{equation}
\end{lemma}

\begin{proof}
Restrict the inverse $T=F^{-1}$ to a half-line $[y_0,\infty)$ on
which it is positive. Then $T(y)\to\infty$ and $T(y)=o(y)$. For
arbitrarily large dyadic numbers $Y=2^k$, we have
\begin{equation}
 \Delta_Y:=T(2Y)-T(Y)\geq \frac{T(2Y)}{k^2}.
 \label{eq:dyadic-growth}
\end{equation}
Otherwise, $T(2^{k+1})/T(2^k)\leq(1-1/k^2)^{-1}$ eventually, and
the convergent product of these factors would bound $T$.

Fix such a $Y$, set $\alpha=Y^2/(100T(2Y))$, and define
\[
 W(y)=\inf_{v\geq y_0}\left(T(v)+\frac{(y-v)^2}{2\alpha}\right),
 \quad Y\leq y\leq3Y.
\]
The minimized function is continuous and tends to infinity with $v$,
so the infimum is attained. Any minimizing $v$ satisfies
$Y/2\leq v\leq y$. A point $v>y$ gives a larger value than $v=y$.
For $v<Y/2$ and $y\geq Y$, we have
\[
 (y-v)^2-(y-Y)^2=(Y-v)(2y-v-Y)\geq Y^2/4.
\]
The additional quadratic cost, at least $Y^2/(8\alpha)$, exceeds
$T(Y)$, and $T(v)>0$. This proves the other bound. We have
$W(Y)\leq T(Y)$ and $W(3Y)\geq T(2Y)$. For the latter, if
$v<2Y$ the quadratic cost alone is at least $Y^2/(2\alpha)$,
and if $v\geq2Y$ use monotonicity of $T$.

The function $W$ is Lipschitz on $[Y,3Y]$, since the infimum can be
restricted to $[Y/2,3Y]$, on which the competing quadratics have
uniformly bounded derivatives in $y$. Absolute continuity and
$W(3Y)-W(Y)\geq\Delta_Y$ give an interior point of
differentiability $y$ where $q=W'(y)\geq\Delta_Y/(4Y)$. Choose any
minimizer $v$ there. The function
\[T(v)+(y+\eta-v)^2/(2\alpha)-W(y+\eta)\] is nonnegative and vanishes
at $\eta=0$, so its derivative there is zero. Hence $q=(y-v)/\alpha$.
Comparing the minimizer $v$ with $v+h$ at the same $y$ gives, for
every $h$ with $v+h\geq y_0$,
\begin{equation}
 T(v+h)\geq T(v)+q h-\frac{h^2}{2\alpha}.
 \label{eq:inverse-support}
\end{equation}
The displacement bounds and \eqref{eq:dyadic-growth} give
\[
 0<q\leq \frac{3Y}{\alpha}=o(1),\quad
 p:=1/q\leq C Y(\log Y)^2,\quad
 \alpha q\geq \frac{cY}{(\log Y)^2}.
\]
Indeed, $Y/\alpha=100T(2Y)/Y=o(1)$, while
$q\geq T(2Y)/(4Yk^2)$ and
$\alpha q\geq Y/(400k^2)$. In the bound for $p$ we have used
$T(2Y)\geq1$ for large $Y$. Put $x=T(v)$, so
$F(x)=v\in[Y/2,3Y]$ and $x\to\infty$. For
$|\sigma|\leq12\log p$, take
$h=\sigma+\epsilon$, where
$\epsilon=(12\log p+1)^2/(\alpha q)$. The preceding bounds give
$\epsilon=O((\log Y)^4/Y)=o(1)$ and $v+h\geq y_0$ for large $Y$.
Uniformly for both signs of $\sigma$, $h^2/(2\alpha q)\leq\epsilon$
and \eqref{eq:inverse-support} gives
$T(v+h)\geq x+\sigma/p$. The latter argument of $F$ lies in its
domain for large $Y$, since $x\to\infty$ and $(\log p)/p\to0$.
Applying the increasing function $F$ yields
$F(x+\sigma/p)\leq v+\sigma+\epsilon$.
Since $Y/2\leq F(x)\leq3Y$, the bounds for $p$ and $\alpha q$
give \eqref{eq:inverse-majorant-rates}. Let $Y$ tend to infinity through the
chosen sequence, passing to a subsequence for decreasing errors.
\end{proof}

\subsection{Lower bound in Theorem~\ref{thm:infinite}}
If $f$ has finite lower order $\lambda$, take P\'olya peaks $a_j$
of order $\lambda$ and apply Lemma~\ref{lem:seed} with $d=a_j$ and
$p=4$. The peak property gives $B(a_j e^{1/2})\leq C_\lambda B(a_j)$.
We obtain $r_j\geq a_j$ with $b(r_j)/B(r_j)$ bounded below. Along
these radii $\log\log B(r_j)\to\infty$, so the limsup in
\eqref{eq:constants} is at least zero.

Suppose next that $f$ has infinite lower order. By the maximum
modulus principle, $F(x)=\log B(e^x)$ is continuous and strictly
increasing for large $x$. Infinite lower order means
$F(x)/x\to\infty$. Choose $x_j,p_j,\epsilon_j$ by
Lemma~\ref{lem:infinite-peaks}. Exponentiating
\eqref{eq:inverse-majorant} gives \eqref{eq:power-majorant}
with $a_j=e^{x_j}$ and $A_j=e^{\epsilon_j}B(a_j)$.
Apply Lemma~\ref{lem:local-lower} at these parameters. For the
resulting $r_j\geq a_j$, monotonicity gives $B(r_j)\geq B(a_j)$ and
$\log\log B(r_j)\geq\log F(x_j)$. Hence
\[
 \frac{b(r_j)}{B(r_j)\log\log B(r_j)}
 \geq -e^{\epsilon_j}\frac{2\log p_j+C\log\log p_j}{\log F(x_j)}
 \geq -2-o(1).
\]
This proves $C(\infty)\geq-2$.

\section{Preliminaries for the extremal constructions}
\label{sec:prelim}

\subsection{Concentration of Riesz mass}
Write $\D_t=\{w\in\C:|w|<t\}$.
For $0<t<1$, let
\begin{equation}
 k_t(w)=\log\frac{|w|}{t}+\frac12\left(1-\frac{|w|^2}{t^2}\right),
 \quad 0<|w|<t.
 \label{eq:kernel}
\end{equation}
Set $k_t(0)=-\infty$ and extend $k_t$ by zero to $|w|\geq t$.
Its value and radial derivative vanish at $|w|=t$, and $k_t\leq 0$.
For the Euclidean Laplacian, we have
\begin{equation}
  \Delta k_t=2\pi\delta_0-\frac{2}{t^2}\mathbf 1_{\D_t}\dd A
  \label{eq:kernel-lap}
\end{equation}
as a distribution, where $\dd A$ denotes Euclidean area measure.

\begin{lemma}\label{lem:concentration}
Let $W$ be a continuous subharmonic function on $\C$. Let $(U_j)$ be a
locally finite family of pairwise disjoint bounded domains and let
$\psi_j\colon\D_{t_j}\to U_j$ be conformal, extending conformally across
$\overline{\D_{t_j}}$, where $0<t_j<1$. Put $a_j=\psi_j(0)$ and
$\zeta_j=\psi_j^{-1}$. Suppose that on each $U_j$,
\begin{equation}
  \Delta W\geq 4V_j |\zeta_j'|^2\dd A,\quad V_j>0.
  \label{eq:local-curvature}
\end{equation}
For $m_j=\lfloor 2t_j^2 V_j\rfloor$, define $u=W+m_j k_{t_j}\circ\zeta_j$
on $U_j$ when $m_j>0$, and $u=W$ elsewhere. Then $u$ is subharmonic and
$u\leq W$. Near $a_j$ with $m_j>0$ one has
$u(z)=m_j\log|z-a_j|+O(1)$.
\end{lemma}

\begin{proof}
Each added term has zero value and first derivatives on the boundary
of its domain. Its distributional Laplacian on $\C$ equals
\[
  2\pi m_j\delta_{a_j}
  -\frac{2m_j}{t_j^2}|\zeta_j'|^2\mathbf 1_{U_j}\dd A.
\]
The negative density is dominated by \eqref{eq:local-curvature}.
Local finiteness and disjointness give $\Delta u\geq0$. The resulting
subharmonic representative agrees with the displayed function away
from the centers by continuity. At a center with $m_j>0$ the
function tends to $-\infty$ with singularity $m_j\log|z-a_j|+O(1)$.
Thus it also has the correct value there. The bound $u\leq W$
follows from $k_{t_j}\leq0$.
\end{proof}

\subsection{Weighted interpolation for an entire minorant}

Approximation of subharmonic functions by logarithms of entire
functions has been developed in several settings. Yulmukhametov
\citep{Yulmukhametov85} obtained pointwise approximation of
finite-order weights outside small exceptional sets. Lyubarskii and
Malinnikova \citep{LyubarskiiMalinnikova01} studied integral
approximation, and Chyzhykov \citep{Chyzhykov05} obtained sharp
approximation rates under conditions on the Riesz measure.
For one-sided bounds by local averages and for the distribution of
prescribed zeros, see Khabibullin \citep{Khabibullin21,Khabibullin24}.
Here the required entire function must be small at the prescribed
clusters and close to the majorant at a separate set of points.
Those second values give a lower bound for its maximum modulus.

Write $s_n=\sqrt n$ and $c_n=-s_n$. The spacing of consecutive $s_n$
is of order $1/s_n$. Thus values at the $c_n$ determine a lower bound
for $B_f(r)$ up to the change in the majorant over an interval of
length $O(1/r)$. The following lemma imposes the values using a
single weight for $\bar\partial$.

\begin{lemma}\label{lem:realization}
Suppose that $u$ is subharmonic on $\C$ and continuous and finite
on $\{|z|\leq2\}$. Let $n$ run through all integers at least $n_0$,
where $s_{n_0}\geq4$. Suppose that
\[
 0<h_n\leq(100s_n)^{-1},\quad
 |u(z)-U_n|\leq1\quad (z\in D(c_n,h_n))
\]
for real numbers $U_n$. There is an entire function $f$ with
\begin{equation}
 f(0)=1,\quad f(c_n)=h_n(1+s_n)^{-3}e^{U_n}
 \quad(n\geq n_0)
 \label{eq:interpolated-values}
\end{equation}
and, for $|z|\geq3$ and $0<\eta\leq1$,
\begin{equation}
 \log |f(z)|\leq\sup_{D(z,\eta)}u+C(1+|z|)^2-\log\eta+C_u .
 \label{eq:weighted-upper}
\end{equation}
If $u(z)=m\log|z-a|+O(1)$ near a point $a$ outside
$\overline D(0,2)\cup\bigcup_n\overline D(c_n,h_n)$, with $m$ a
positive integer, then $\ord_a f\geq m$. Here $C$ is absolute, and
$C_u$ may depend on the weight and the interpolation data.
\end{lemma}

\begin{proof}
Let $P(z)=\sin(\pi z^2)$. It has a double zero at zero and a simple
zero at each $c_n$. If $w=c_n+\zeta$ with $|\zeta|\leq h_n$, then
\[
 w^2-n=-2s_n\zeta+\zeta^2,\quad
 |P(w)|\asymp s_n|\zeta|.
\]
Indeed, $|w^2-n|<1/10$ there, so the sine of $\pi(w^2-n)$ is
comparable in absolute value to $|w^2-n|$. The disks
$D(c_n,h_n)$ are pairwise disjoint by the spacing of the $s_n$.
Choose smooth cutoffs $\chi_n$ supported in these disks, equal
to $1$ on $D(c_n,h_n/2)$, with
$|\bar\partial\chi_n|\leq C/h_n$. Take also a smooth cutoff
$\chi_0$ supported in $D(0,1/2)$ and equal to $1$ near zero.
Define the smooth, locally finite sum
\[
 g(z)=\chi_0(z)+\sum_{n\geq n_0}v_n\chi_n(z),\quad
 v_n=h_n(1+s_n)^{-3}e^{U_n}.
\]

Set \[\phi=2u+2\log|P|+\log(1+|z|^2),\] so that
$\phi_{z\bar z}\geq(1+|z|^2)^{-2}\dd A$ as measures.
On the support of $\bar\partial\chi_n$ the factors satisfy
$|P|\geq c s_n h_n$, $1+|z|^2\asymp s_n^2$, and
$|u-U_n|\leq1$. Consequently, we have
\begin{align}
 \int_{\C} |v_n\bar\partial\chi_n|^2(1+|z|^2)^2e^{-\phi}\dd A
 \leq C |v_n|^2 e^{-2U_n}h_n^{-2}
 =C(1+s_n)^{-6}.
 \label{eq:weighted-data}
\end{align}
The contribution near the origin is finite because $P$ is nonzero
on the transition annulus of $\chi_0$ and $u$ is bounded there.
By \eqref{eq:weighted-data}, the sum of the contributions is finite.
One also has
\begin{equation}
 \int_{\C}|g|^2e^{-2u}\dd A<\infty,
 \label{eq:unweighted-data}
\end{equation}
since each disk contributes at most
\[C|v_n|^2 e^{-2U_n}h_n^2=C h_n^4(1+s_n)^{-6}.\]

We apply the weighted estimate of H\"ormander
\citep{Hormander65} with the singular weight $\phi$. Let
$\kappa(z)=(1+|z|^2)^{-2}$ and set
\[
 \Gamma=\int_{\C}|\bar\partial g|^2\kappa^{-1}e^{-\phi}\dd A.
\]
By \eqref{eq:weighted-data}, we have $\Gamma<\infty$. To justify the
singular-weight estimate, let $\phi_\varepsilon=\phi*\rho_\varepsilon$,
where $\rho_\varepsilon$ is a fixed nonnegative smooth radial
probability mollifier dilated to radius $\varepsilon$. The monotonicity
of circular means implies $\phi_\varepsilon\downarrow\phi$ as
$\varepsilon\downarrow0$. Moreover, we have
\[
 (\phi_\varepsilon)_{z\bar z}\geq\kappa*\rho_\varepsilon
 \geq e^{-2\varepsilon}\kappa .
\]
The second inequality follows from $|\nabla\log\kappa|\leq2$.
For the smooth strictly subharmonic weight $\phi_\varepsilon$ on
$\C$, the one-variable $L^2$ estimate gives a distributional
solution $v_\varepsilon$ of $\bar\partial v_\varepsilon=\bar\partial g$
such that
\[
 \int_{\C}|v_\varepsilon|^2e^{-\phi_\varepsilon}\dd A
 \leq
 \int_{\C}\frac{|\bar\partial g|^2}{(\phi_\varepsilon)_{z\bar z}}
              e^{-\phi_\varepsilon}\dd A
 \leq e^{2\varepsilon}\Gamma .
\]
The last bound uses $\phi_\varepsilon\geq\phi$ and is global,
including when the supports of the data run to infinity.
For $0<\varepsilon\leq\varepsilon_0$, monotonicity gives the same
upper bound for $\int |v_\varepsilon|^2 e^{-\phi_{\varepsilon_0}}\dd A$.
In particular, we obtain weak $L^2_{\mathrm{loc}}$ convergence
along a diagonal subsequence to a distributional solution $v$.
For each fixed $\varepsilon_0>0$, weak lower semicontinuity on compact
disks and then exhaustion of the plane yield
\[\int_{\C}|v|^2e^{-\phi_{\varepsilon_0}}\dd A\leq\Gamma.\]
Monotone convergence as $\varepsilon_0\downarrow0$ gives
\begin{equation}
 \int_{\C}|v|^2e^{-\phi}\dd A\leq\Gamma.
 \label{eq:weighted-l2}
\end{equation}

By the distributional Cauchy--Riemann equation, $f=g-v$ has an
entire representative. Near zero and each $c_n$ the data $g$ are
constant, so there $v$ also has a holomorphic representative.
Near zero the weight $e^{-\phi}$ is comparable to $|z|^{-4}$.
Near $c_n$ it is comparable to $|z-c_n|^{-2}$, with constants
allowed to depend on $n$. If a holomorphic function $V$ satisfies
$\int |V(z)|^2|z-a|^{-2k}\dd A(z)<\infty$ near $a$ for an
integer $k\geq1$, then $\ord_a V\geq k$ by integrating the
leading Taylor term in polar coordinates. Thus $v(0)=v(c_n)=0$
and \eqref{eq:interpolated-values} holds. Near any stated point $a$
we have $g=0$ and $e^{-\phi}\geq c_a|z-a|^{-2m}$, using the
local upper bound for $|P|$. The same integrability argument
applied to $f=-v$ gives $\ord_a f\geq m$.

Finally, $|P(w)|\leq e^{\pi|w|^2}$. For $w\in D(z,\eta)$, we have
\[
 |v(w)|^2 e^{-2u(w)}
 = |v(w)|^2 e^{-\phi(w)} |P(w)|^2(1+|w|^2)
 \leq |v(w)|^2 e^{-\phi(w)}e^{C(1+|z|)^2}
\]
almost everywhere. Using \eqref{eq:unweighted-data} for $g$,
\eqref{eq:weighted-l2} for $v$, and the submean inequality for
$|f|^2$ on $D(z,\eta)$ gives
\[
 |f(z)|^2\leq C_u'
 \frac{\exp\bigl(2\sup_{D(z,\eta)}u+C(1+|z|)^2\bigr)}{\eta^2}.
\]
Taking logarithms gives \eqref{eq:weighted-upper}.
\end{proof}

\section{The normalized mass bound in the exponential model}
\label{sec:model}

The number $2$ in the preceding Green function proof also has a
local interpretation for subharmonic weights. Consider the profile
$W_0(z)=e^{\Re (z)}$. Under the coordinate $\xi=e^{z/2}$ it is
$|\xi|^2$. The disk with center $1$ and radius $1$ has boundary
identity $|\xi|^2=2\Re(\xi)$. The next proposition identifies how much
mass can be moved to its center while retaining $W_0$ outside a
compact set.

\begin{proposition}\label{prop:model-mass}
Let $u$ be subharmonic on $\C$, with $u\leq W_0$ and
$u=W_0$ off a compact set. Then
\[
 \frac{\Delta u}{2\pi}(\{0\})<2.
\]
Every mass $m\in[0,2)$ occurs under these conditions.
More generally, if $u\leq W_0$ has an atom of mass at least $m>0$ at
zero, then on
\[
 \Omega=\{2\operatorname{Log}\xi:|\xi-1|<1\}
\]
one has
\begin{equation}
 u(z)\leq 2\Re(e^{z/2})+m\log|e^{z/2}-1|.
 \label{eq:model-upper}
\end{equation}
\end{proposition}

\begin{proof}
On $\Omega$ write $\xi=e^{z/2}$. The function on the
right of \eqref{eq:model-upper} is harmonic except for a
logarithmic pole of mass $m$ at zero. Subtract it from $u$
and take the subharmonic representative across the pole. Its
upper boundary limit on the finite boundary of $\Omega$ is
at most zero since $|\xi-1|=1$ there. For $X>0$ truncate
$\Omega$ by $\Re(\xi)>-X$. On the new boundary segment
$|\xi|=e^{-X/2}$, and
\[
 |\xi|^2-2\Re(\xi)-m\log|\xi-1|=O_m(e^{-X/2})
\]
uniformly on the segment for large $X$. The maximum principle on
the truncated bounded domain, followed by $X\to\infty$, proves
\eqref{eq:model-upper}.

For $m=2$, the right side equals $W_0(z)+2k_1(\xi-1)$, where
$k_1$ has the formula \eqref{eq:kernel} at $t=1$. It is strictly
less than $W_0$ at every finite point of $\Omega$. The domain
contains the whole negative real axis, which contradicts
$u=W_0$ off a compact set when the atom has mass at least $2$.

For $0<m<2$ choose $\sqrt{m/2}<t<1$. In
$\{2\operatorname{Log}\xi:|\xi-1|<t\}$ add
$m k_t(\xi-1)$ to $W_0$ and extend by $W_0$ outside. The disk in
the $\xi$ coordinate has compact image, and
$\Delta W_0=4|(\exp(z/2))'|^2\dd A$. The negative part of the
added Laplacian is at most this density because $m\leq2t^2$.
The value and first derivatives match across the boundary, as
in Lemma~\ref{lem:concentration}. The resulting weight has atom
$m$ at zero. For $m=0$ take $W_0$ itself.
\end{proof}

The same calculation measures the inward cost of a larger atom.
For $m>2$, expansion of the logarithm in \eqref{eq:model-upper}
gives, as $x\to-\infty$ within $\Omega$,
\begin{equation}
 u(x+iy)\leq -(m-2)e^{x/2}\cos(y/2)+O_m(e^x).
 \label{eq:model-cost}
\end{equation}
For $y$ in a fixed compact subinterval of $(-\pi,\pi)$ the
negative term is larger in magnitude than the radial profile
$e^x$. This is the same inward comparison used in
\eqref{eq:inward-cost}, where a circle on which $u$ is bounded
below limits the mass available near each arc of the outer circle.

\section{The construction at finite lower order}
\label{sec:finite}

\subsection{Conformal coordinates and the placement of centers}
Write $L=\log\lambda$, $t=1-L^{-1}$, and let
\begin{equation}
 H(t)=\max_{|w|\leq t}|\operatorname{Log}(1+w)|,\quad d=2+4H(t),
 \label{eq:H-def}
\end{equation}
where $\operatorname{Log}$ is the principal logarithm. The real part
of $1+w$ is positive on this disk, so $H(t)\leq \log L+\pi/2$ for
$\lambda$ sufficiently large. In particular,
$d=O(1+\log\log\lambda)$.
For $a\ne0$, define
\begin{equation}
  \psi_a(w)=a\exp\left(\frac{2}{\lambda}\operatorname{Log}(1+w)\right),
  \quad |w|<t.
  \label{eq:finite-chart}
\end{equation}
For $\lambda$ sufficiently large this is univalent on a neighborhood
of $\overline{\D_t}$. Indeed, the imaginary parts of
$(2/\lambda)\operatorname{Log}(1+w)$ lie in an interval of length at
most $2\pi/\lambda$. The inequality $|e^v-1|\leq |v|e^{|v|}$ shows
that its image is contained in $D(a,d|a|/\lambda)$.

Let $N=\lfloor\lambda/(20d)\rfloor$ and $h=8d/(\lambda N)$.
Take centers
\begin{equation}
    a_j=r_j e^{i\vartheta_j},\quad
    \vartheta_j=\frac{j\bmod N}{N},\quad r_j=e^{jh},
    \label{eq:finite-centers}
\end{equation}
for integers $j\geq j_0$, where $j_0$ is chosen so that $r_{j_0}\geq10$.
The disks $D(a_j,dr_j/\lambda)$ are pairwise disjoint. For indices
congruent modulo $N$, the radial distance divided by $r_j+r_k$ is
at least \[\tanh(Nh/2)=\tanh(4d/\lambda)>d/\lambda.\] For indices in
different congruence classes with $r_j$ and $r_k$ within a factor of
two, the angle difference is at least $1/N$ and less than $1$.
The distance is at least $2\sqrt{r_jr_k}/(\pi N)$. This exceeds
$d(r_j+r_k)/\lambda$
since $(r_j+r_k)/\sqrt{r_jr_k}\leq3$. When the radii differ by a
factor greater than two, radial distance alone gives the separation.

For every sufficiently large $r$ there is an index $j$ with
\begin{equation}
 |\log(r/r_j)|\leq h/2,\quad
 h\leq 320d^2/\lambda^2.
 \label{eq:finite-cover}
\end{equation}
The first estimate is the spacing of the logarithms of the radii,
and the second follows from $N\geq\lambda/(40d)$.
All the centers lie in the sector $0\leq\arg z<1$. Since
$d/\lambda<\cos(1)/2$ for large $\lambda$, the chart images lie in
the right half-plane. The negative real axis is therefore available
for the interpolation points in Lemma~\ref{lem:realization}.

\subsection{Upper bound in Theorem~\ref{thm:finite}}
Use $W(z)=|z|^\lambda$. In the image of \eqref{eq:finite-chart}, the
coordinate $\zeta_j=\psi_{a_j}^{-1}$ satisfies
\[
  W(z)=r_j^\lambda |1+\zeta_j(z)|^2,
  \quad \Delta W=4r_j^\lambda|\zeta_j'|^2\dd A.
\]
Apply Lemma~\ref{lem:concentration} to obtain a weight $u\leq W$
with atoms of multiplicities $m_j=\lfloor 2t^2r_j^\lambda\rfloor$.
It agrees with $W$ on the left half-plane. For $s_n=\sqrt n$ choose
$h_n=s_n^{-\lambda-2}$ and $U_n=s_n^\lambda$.
On $D(-s_n,h_n)$ the difference between $u$ and $U_n$ is
$O_\lambda(s_n^{\lambda-1}h_n)=O_\lambda(s_n^{-3})$.
Apply Lemma~\ref{lem:realization} after discarding finitely many
interpolation points. We obtain $f=f_\lambda$ with $f(0)=1$ and
$\ord_{a_j}f\geq m_j$. Taking $\eta=r^{-1}$ in
\eqref{eq:weighted-upper} gives
\begin{equation}
  B_f(r)\leq (r+r^{-1})^\lambda+O_\lambda(r^2)
  =r^\lambda+O_\lambda(r^{\lambda-2}),
  \label{eq:finite-B-upper}
\end{equation}
where $\lambda$ is sufficiently large. For the matching growth
bound choose $n=\lfloor r^2\rfloor$. Then
$s_n\leq r$ and $r-s_n=O(r^{-1})$. The interpolation and the
monotonicity of $B_f$ give
\begin{align}
 B_f(r)\geq \log|f(-s_n)|
    =s_n^\lambda+\log h_n-3\log(1+s_n)
 \geq r^\lambda-O_\lambda(r^{\lambda-2}).
 \label{eq:finite-B-lower}
\end{align}
This proves \eqref{eq:finite-type} and the assertions about order
and lower order.

Now use $j$ from \eqref{eq:finite-cover} and put $z_r=ra_j/r_j$.
On $D(z_r,r^{-1})$, we have
\begin{equation}
    |\zeta_j(z)|\leq K\frac{d^2}{\lambda}
    \label{eq:finite-close}
\end{equation}
with an absolute $K$ for large $\lambda$ and all sufficiently large
$r$ depending on $\lambda$. To see this, the branch of
$\operatorname{Log}(z/a_j)$ near $z/a_j=1$ satisfies
\[|\operatorname{Log}(z/a_j)|\leq C(h+r^{-2})\] on this disk. Apply
$|e^v-1|\leq |v|e^{|v|}$ to
$v=(\lambda/2)\operatorname{Log}(z/a_j)$. The bound is less than $t$
when $\lambda$ is large. The resulting value belongs to $\D_t$ and
substitution into \eqref{eq:finite-chart} gives $z$, verifying the use
of the inverse coordinate throughout $D(z_r,r^{-1})$.

By \eqref{eq:kernel}, \eqref{eq:finite-close}, and $t\geq1/2$, we have
\begin{equation}
  k_t(\zeta_j(z))\leq -\log\lambda+2\log d+K_1,
  \label{eq:k-finite}
\end{equation}
where $K_1$ is absolute. Put \[q_\lambda=\log\lambda-2\log d-K_1,\]
which is positive for large $\lambda$. Using the upper weight estimate
at $z_r$ and \[m_j\geq 2t^2 e^{-\lambda h/2}r^\lambda-1\] gives
\[
 b_f(r)\leq(r+r^{-1})^\lambda
 -\bigl(2t^2e^{-\lambda h/2}r^\lambda-1\bigr)q_\lambda
 +O_\lambda(r^2).
\]
The right side is negative for large $\lambda$ and sufficiently large
$r$. Dividing by $B_f(r)>0$ and using \eqref{eq:finite-B-upper} yields
\[
  \limsup_{r\to\infty}\frac{b_f(r)}{B_f(r)}
  \leq 1-2t^2e^{-\lambda h/2}q_\lambda.
\]
Finally, $t^2=1-O(1/\log\lambda)$ and
$\lambda h=O(d^2/\lambda)$. Thus the last expression is at most
\[-2\log\lambda+O(1+\log d).\] By \eqref{eq:H-def},
$\log d=O(1+\log\log\log\lambda)$. Since $f_\lambda$ has lower
order exactly $\lambda$, it is admissible for the infimum defining
$C(\lambda)$. This proves the upper bound in \eqref{eq:finite-two-sided}.
Together with Section~\ref{sec:peaks} it gives the claimed limit.

\section{The construction at infinite lower order}
\label{sec:infinite}

\subsection{Conformal coordinates and the placement of centers}
For $a=se^{i\theta}$ with $s>e^4$, set $t_s=1-1/\log s$ and use
\begin{equation}
  \psi_a(w)=a+2e^{i\theta}\operatorname{Log}(1+w),
  \quad |w|<t_s.
  \label{eq:infinite-chart}
\end{equation}
The map is conformal on a neighborhood of the closed disk and its image
lies in $D(a,d(s))$ with $d(s)=10(1+\log\log s)$ because of
\[2H(t_s)\leq 2\log\log s+\pi.\] For $s\geq s_0=e^4$, define
\begin{equation}
  Q(s)=\int_{s_0}^s\frac{x}{100d(x)^2}\dd x,\quad
  \theta(s)=\int_{s_0}^s\frac{1}{4d(x)}\dd x.
  \label{eq:spiral}
\end{equation}
Choose $r_j$ so that $Q(r_j)=j$ and put $a_j=r_j e^{i\vartheta_j}$,
where $\vartheta_j=\theta(r_j)-\lfloor\theta(r_j)\rfloor$.
We use only indices $j$ sufficiently large. The reduction modulo
$1$ keeps the chart images in the right half-plane for large $j$.

For these indices the disks $D(a_j,d(r_j))$ are pairwise disjoint.
Indeed, suppose $j<k$ and $|r_k-r_j|\leq d(r_j)+d(r_k)$.
For large $j$, this implies $r_k<2r_j$ by the growth bound for $d$.
Since $d(2r_j)\leq2d(r_j)$, it follows that $r_k-r_j\leq3d(r_j)$.
From $Q(r_k)-Q(r_j)\geq1$ and
$Q'(s)\leq r_j/(50d^2(r_j))$ on $[r_j,r_k]$ we obtain
\[
  r_k-r_j\geq\frac{50d(r_j)^2}{r_j}.
\]
The unreduced difference $\theta(r_k)-\theta(r_j)$ is at least
$25d(r_j)/(4r_j)$ and at most $3/4$. The reduced angle difference in
absolute value is either the same or at least $1/4$. In either case
it is at least $25d(r_j)/(4r_j)$ for large $j$ and at most $1$.
The angular part of the distance between the centers is then at
least $50d(r_j)/(4\pi)>3d(r_j)$, by
$\sin x\geq2x/\pi$ for $0\leq x\leq\pi/2$.
This proves disjointness. For every sufficiently large $r$ some $r_j$
satisfies
\begin{equation}
  |r-r_j|=O\left(\frac{d(r)^2}{r}\right).
  \label{eq:infinite-cover}
\end{equation}
Indeed, choose the integer $j$ nearest $Q(r)$. First $r_j\in[r/2,2r]$
for large $r$, as the increments of $Q$ between $r/2,r,2r$ tend to
infinity. The estimate follows from the lower bound for $Q'$ on
$[r/2,2r]$.

\subsection{Upper bound in Theorem~\ref{thm:infinite}}
Use $W(z)=e^{|z|}$, a continuous radial subharmonic function. In the
image of \eqref{eq:infinite-chart}, the inverse is
\[\zeta_j(z)=\exp(e^{-i\vartheta_j}(z-a_j)/2)-1.\] Since
\[r_j+\Re(e^{-i\vartheta_j}(z-a_j))\leq |z|,\] we have
\[
  4e^{r_j}|\zeta_j'(z)|^2
  =\exp\bigl(r_j+\Re(e^{-i\vartheta_j}(z-a_j))\bigr)
  \leq e^{|z|}\leq\frac{\Delta W}{\dd A}(z).
\]
Construct $u$ by Lemma~\ref{lem:concentration}, with
$m_j=\lfloor 2t_{r_j}^2e^{r_j}\rfloor$. Take the interpolation
data $U_n=e^{s_n}$ and $h_n=e^{-2s_n}$. The disks on the negative
real axis are in the region where $u=W$, and
$|W(z)-e^{s_n}|=O(e^{s_n}h_n)$ on $D(-s_n,h_n)$. By 
Lemma~\ref{lem:realization}, taking $\eta=r^{-2}$ gives
\begin{equation}
  B_f(r)\leq e^{r+r^{-2}}+O(r^2)=(1+O(r^{-2}))e^r.
  \label{eq:infinite-B-upper}
\end{equation}
For the lower bound, take $n=\lfloor r^2\rfloor$. Then
\[
 B_f(r)\geq \log|f(-s_n)|=e^{s_n}-2s_n-3\log(1+s_n)
     \geq e^r(1-O(r^{-1})).
\]
Thus $B_f(r)=e^r(1+O(r^{-1}))$, which gives infinite lower order.

For the minimum modulus, take $j$ from \eqref{eq:infinite-cover}
and $z_r=ra_j/r_j$. For $z\in D(z_r,r^{-2})$,
\[
   |\zeta_j(z)|\leq K\frac{d(r)^2}{r}.
\]
This follows from the explicit exponential formula and
$|z-a_j|\leq |r-r_j|+r^{-2}$. The bound is less than $t_{r_j}$ for
large $r$, and substitution into \eqref{eq:infinite-chart} verifies
that the inverse coordinate is valid on the disk. Consequently, we have
\[
 k_{t_{r_j}}(\zeta_j(z))\leq-\log r+2\log d(r)+O(1),\quad
 m_j=2e^r+O(e^r/\log r).
\]
Apply \eqref{eq:weighted-upper} at $z_r$ with $\eta=r^{-2}$.
Using $W(z)\leq e^{r+r^{-2}}$ on this disk gives
\[
  b_f(r)\leq -2e^r\log r+O\bigl(e^r(1+\log\log\log r)\bigr).
\]
This completes \eqref{eq:infinite-growth-main}. The growth estimates
give $\log\log B_f(r)=\log r+O(r^{-2})$, so that
\[
 B_f(r)\log\log B_f(r)\leq (1+o(1))e^r\log r.
\]
Since $b_f(r)$ is eventually negative, the limsup in the definition
of $C(\infty)$ is at most $-2$ for this function. The lower bound in
Section~\ref{sec:peaks} shows that it equals $-2$.

\section{Consequences for the radii of lower bounds}
\label{sec:consequences}

\subsection{A quantitative subsequence at infinite lower order}

We derive a quantitative lower-bound estimate along a suitable subsequence of radii.

\begin{corollary}\label{cor:quantitative}
For every entire function of infinite lower order with $f(0)=1$
there are arbitrarily large $r$ such that
\begin{equation}
 \frac{b_f(r)}{B_f(r)\log\log B_f(r)}
 \geq -2-C\,\frac{1+\log\log\log B_f(r)}{\log\log B_f(r)}.
 \label{eq:quantitative-subsequence}
\end{equation}
The constant $C$ is absolute.
\end{corollary}

\begin{proof}
Use $a_j=e^{x_j}$ and the parameters in
Lemma~\ref{lem:infinite-peaks}, with $v_j=\log B_f(a_j)$.
The resulting $r_j\in I_{a_j,p_j}$ from
Lemma~\ref{lem:local-lower} satisfies
\[
 0\leq p_j\log(r_j/a_j)
 \leq 2\log(1+1/(8\log p_j))=O(1/\log p_j).
\]
By \eqref{eq:inverse-majorant} and monotonicity,
$\log B_f(r_j)=v_j+o(1)$. On the other hand, by
\eqref{eq:inverse-majorant-rates},we have
\[
 2\log p_j+C_1\log\log p_j
 \leq 2\log v_j+C_2(1+\log\log v_j),
 \quad e^{\epsilon_j}=1+O\bigl((\log v_j)^4/v_j\bigr).
\]
Apply \eqref{eq:local-bound} with
$A_j=e^{\epsilon_j}B_f(a_j)$ and divide by
$B_f(r_j)\log\log B_f(r_j)$. Since $B_f(a_j)\leq B_f(r_j)$,
the last two estimates give \eqref{eq:quantitative-subsequence}.
\end{proof}

\subsection{Good intervals under regular growth}

The peak sequence is needed for a general function. Under
asymptotically prescribed growth, a majorant is available near
every sufficiently large radius, and the lower estimates can be
read in terms of the measure of the exceptional radii. The first
case below concerns finite lower order. In the second case the
variable power is simply the anchor radius $a$.

\begin{proposition}\label{prop:regular}
Let $f$ be entire with $f(0)=1$.
\begin{enumerate}
\item Suppose $B_f(r)\sim Lr^\lambda$, where $L>0$ and
$\lambda$ is sufficiently large. On $I_{a,\lambda}$, outside a
subset of relative measure at most $C(\log\lambda)^{-2}$,
\[
 \frac{b_f(r)}{B_f(r)}
 \geq -(1+o(1))(2\log\lambda+C\log\log\lambda)
 \quad(a\to\infty)
\]
for fixed $\lambda$. The $o(1)$ is uniform on the interval.
\item Suppose $B_f(r)\sim Le^r$, where $L>0$. Define
\[
 E(a)=\sup_{t\geq a-13\log a}
       \left|\log\frac{B_f(t)}{Le^t}\right|.
\]
On $I_{a,a}$, outside a subset of relative measure at most
$C(\log a)^{-2}$, one has
\begin{equation}
 \frac{b_f(r)}{B_f(r)\log\log B_f(r)}
 \geq -2-C\left(\frac{\log\log a}{\log a}
             +\frac{(\log a)^2}{a}+E(a)\right).
 \label{eq:regular-bound}
\end{equation}
\end{enumerate}
\end{proposition}

\begin{proof}
In the finite case put $p=\lambda$. The relation
$B_f(t)/(Lt^\lambda)\to1$ is uniform over
$|\log(t/a)|\leq 12(\log\lambda)/\lambda$ as $a\to\infty$.
Thus \eqref{eq:power-majorant} holds with
$A=(1+o(1))B_f(a)$. Apply Lemma~\ref{lem:local-lower} and use
$r\geq a$ on $I_{a,p}$.

In the second case put $p=a$ and write $t=ae^{\sigma/a}$.
For $|\sigma|\leq12\log a$ and large $a$ one has
\[
 t\geq a-12\log a,\quad
 t-a=\sigma+O((\log a)^2/a).
\]
The definition of $E(a)$ therefore gives
\[
 \log\frac{B_f(t)}{B_f(a)}
 \leq \sigma+O((\log a)^2/a)+2E(a).
\]
Hence \eqref{eq:power-majorant} holds with
$A=B_f(a)e^{O((\log a)^2/a)+2E(a)}$, taking the constant in
the $O$ term positive. Also
\[\log\log B_f(a)=\log a+O_L(a^{-1})+O(E(a)/a).\]
Divide \eqref{eq:local-bound} by $B_f(r)\log\log B_f(r)$ and
use $r\geq a$. For large $a$ depending on $L$, the term
$O_L(a^{-1})$ is absorbed in the right side of
\eqref{eq:regular-bound}.
\end{proof}

\subsection{Minimum modulus of the infinite-order extremal}

We now describe the distribution of radii for which the minimum modulus of our extremal function behaves atypically.

\begin{corollary}\label{cor:local-measure}
Let $f$ be the function in Theorem~\ref{thm:infinite}.
For every $\varepsilon>0$, there is $a_\varepsilon$ such that
for $a\geq a_\varepsilon$,
\begin{equation}
 \left|\left\{r\in[a,a+1]:
   \left|\frac{b_f(r)}{B_f(r)\log\log B_f(r)}+2\right|
       >\varepsilon\right\}\right|
 \leq \frac{C}{(\log a)^2},
 \label{eq:measure-quant}
\end{equation}
where vertical bars outside the set denote Lebesgue measure.
\end{corollary}

\begin{proof}
Write \[D_f(r)=B_f(r)\log\log B_f(r).\] The growth estimate in
Theorem~\ref{thm:infinite} yields
\[D_f(r)=e^r\log r(1+O(r^{-1})).\] Its pointwise minimum-modulus
estimate therefore gives
\[
 \frac{b_f(r)}{D_f(r)}
 \leq-2+O\left(\frac{1+\log\log\log r}{\log r}\right).
\]
This controls all sufficiently large radii from above, including
the interpretation $b_f(r)=-\infty$ on a circle through a zero.
For the lower estimate, use Proposition~\ref{prop:regular} with
$L=1$ and $E(t)=O(t^{-1})$. For each $t\in[a,a+1]$, the
estimate there is at least $-2-C\log\log a/\log a$ outside
a subset of $I_{t,t}$ of length $O((\log a)^{-3})$.

To cover $[a,a+1]$, use anchors $t=a+k/(10\log a)$ in this
interval, beginning at $k=0$. Uniformly on these anchors,
$|I_{t,t}|\sim1/(4\log a)$, so their intervals cover $[a,a+1]$.
There are $O(\log a)$ anchors. The union of their exceptional
sets has length $O((\log a)^{-2})$. For sufficiently large
$a$, both pointwise error bounds are less than $\varepsilon$.
This proves \eqref{eq:measure-quant}.
\end{proof}

The zero circles in this construction have unbounded radii,
and $b_f$ equals $-\infty$ at those radii. Thus the natural
pointwise conclusion in Theorem~\ref{thm:infinite} is a limsup.
The local measure conclusion accounts for the radii between
those zero circles.

\section*{Concluding remarks}

This paper settles Problem 2.33 of Hayman and Lingham by establishing sharp minimum-modulus constants for entire functions of infinite and large finite lower order. Our proof combines Green function estimates, Pólya peaks, infimum convolution, and weighted \(\bar\partial\) interpolation to obtain matching lower bounds and extremal constructions. The analysis also yields quantitative information on the set of radii where the minimum modulus behaves well.

\vskip.05in
	\noindent{\bf Acknowledgements.} 
The present investigation was partially supported by the \textit{Key Project of Education Department of Hunan Province} under Grant no. 25A0668, the \textit{Natural Science Foundation of Changsha} under Grant no. kq2502003 of the P. R. China. 
    
	\vskip.05in
	\noindent{\bf Conflicts of interest.} The author declares that there is no conflict of interest.
	\vskip.05in
	\noindent{\bf Data availability.} Data sharing does not apply to this article, as no datasets were generated or analyzed during the current study.

    \vskip .05in
\noindent{\bf AI use disclosure.} Generative AI was used to assist with English language polishing.
All AI-revised text was checked by the author. The author independently carried out all mathematical work and take full responsibility for the manuscript.


\begin{thebibliography}{99}

\bibitem{Barry62}
P. D. Barry,
\emph{The minimum modulus of small integral and subharmonic functions},
Proc. London Math. Soc. (3) \textbf{12} (1962), 445--495.

\bibitem{Bishop15}
C. J. Bishop,
\emph{Constructing entire functions by quasiconformal folding},
Acta Math. \textbf{214} (2015), 1--60.

\bibitem{Chyzhykov05}
I. Chyzhykov,
\emph{Approximation of subharmonic functions},
St. Petersburg Math. J. \textbf{16} (2005), 591--607.

\bibitem{Drasin96}
D. Drasin,
\emph{The minimum modulus of subharmonic functions of order one
and a method of Fryntov},
J. London Math. Soc. (2) \textbf{54} (1996), 239--250.

\bibitem{DrasinShea72}
D. Drasin and D. F. Shea,
\emph{P\'olya peaks and the oscillation of positive functions},
Proc. Amer. Math. Soc. \textbf{34} (1972), 403--411.

\bibitem{EremenkoSodinShea90}
A. E. Eremenko, M. L. Sodin, and D. F. Shea,
\emph{Minimum of the modulus of an entire function on the sequence
of P\'olya peaks},
J. Soviet Math. \textbf{48} (1990), 386--398.

\bibitem{Hayman52}
W. K. Hayman,
\emph{The minimum modulus of large integral functions},
Proc. London Math. Soc. (3) \textbf{2} (1952), 469--512.

\bibitem{Hayman74}
W. K. Hayman,
\emph{Research problems in function theory: new problems},
in \emph{Proceedings of the Symposium on Complex Analysis,
Canterbury, 1973}, London Math. Soc. Lecture Note Ser., 
Cambridge University Press, Cambridge, 1974, pp.~155--180.

\bibitem{Hayman75}
W. K. Hayman,
\emph{The minimum modulus of integral functions of order one},
J. Anal. Math. \textbf{28} (1975), 171--212.

\bibitem{Hayman78}
W. K. Hayman,
\emph{How quickly can an entire function tend to zero along a curve?},
Enseign. Math. (2) \textbf{24} (1978), 215--223.

\bibitem{HaymanKjellberg83}
W. K. Hayman and B. Kjellberg,
\emph{On the minimum of a subharmonic function on a connected set},
in \emph{Studies in Pure Mathematics}, Birkh\"auser, Basel, 1983,
pp.~291--322.

\bibitem{HaymanLingham}
W. K. Hayman and E. F. Lingham,
\emph{Research Problems in Function Theory},
Problem Books in Mathematics, Springer, Cham, 2019.

\bibitem{Heins48}
M. Heins,
\emph{Entire functions with bounded minimum modulus;
subharmonic function analogues},
Ann. of Math. (2) \textbf{49} (1948), 200--213.

\bibitem{Hormander65}
L. H\"ormander,
\emph{$L^2$ estimates and existence theorems for the $\bar\partial$ operator},
Acta Math. \textbf{113} (1965), 89--152.

\bibitem{Khabibullin21}
B. N. Khabibullin,
\emph{The logarithm of the modulus of an entire function as a minorant
for a subharmonic function outside a small exceptional set},
Azerbaijan J. Math. \textbf{11} (2021), 48--59.

\bibitem{Khabibullin24}
B. N. Khabibullin,
\emph{Distributions of zeros and masses of entire and subharmonic
functions with restrictions on their growth along the strip},
Izv. Math. \textbf{88} (2024), 133--193.

\bibitem{Kjellberg63}
B. Kjellberg,
\emph{A theorem on the minimum modulus of entire functions},
Math. Scand. \textbf{12} (1963), 5--11.

\bibitem{LyubarskiiMalinnikova01}
Y. Lyubarskii and E. Malinnikova,
\emph{On approximation of subharmonic functions},
J. Anal. Math. \textbf{83} (2001), 121--149.

\bibitem{NicksRipponStallard21}
D. A. Nicks, P. J. Rippon, and G. M. Stallard,
\emph{Iterating the minimum modulus: functions of order half, minimal type},
Comput. Methods Funct. Theory \textbf{21} (2021), 653--670.

\bibitem{Popov22}
A. Yu. Popov,
\emph{Lower bound on the minimum modulus of an analytic function on
a circle in terms of a negative power of its norm on a larger circle},
Proc. Steklov Inst. Math. \textbf{319} (2022), 209--236.

\bibitem{RipponStallard21}
P. J. Rippon and G. M. Stallard,
\emph{On subharmonic and entire functions of small order: after Kjellberg},
Int. Math. Res. Not. IMRN (2021), 14267--14295.

\bibitem{Yulmukhametov85}
R. S. Yulmukhametov,
\emph{Approximation of subharmonic functions},
Math. USSR-Sb. \textbf{52} (1985), 387--406.

\end{thebibliography}
\end{document}